\documentclass{amsart}

\usepackage{amsfonts,amssymb}
\usepackage{bm}
\usepackage{graphicx}
\usepackage[hidelinks]{hyperref}

\newtheorem{theorem}{Theorem}
\theoremstyle{plain}

\newtheorem{corollary}{Corollary}

\newtheorem{example}{Example}

\newtheorem{lemma}{Lemma}

\numberwithin{equation}{section}

\begin{document}
\title[Fermat distance]{Fermat distance and Fermat-Wiener index via graph matrices}
\author[Cheng ZENG]{Cheng ZENG}
\address{School of Mathematics and Information Science, Shandong Technology and Business University, 264003, P. R. China}
\email{czeng@sdtbu.edu.cn}
\author[Qingcheng ZENG]{Qingcheng ZENG}
\address{School of Mathematical Science, Beihang University, Beijing  100191, P. R. China}
\email{qczeng@buaa.edu.cn}
\date{}
\thanks{Qingcheng Zeng is the corresponding author.}

\begin{abstract}
We derive a Laplacian formula for the Fermat-Wiener index, also known as the Steiner \(3\)-Wiener index. Let \(L\) be the Laplacian of a connected graph. For each triple of vertices, we multiply the corresponding entries in each column of \(\operatorname{adj}(I+tL)\) and sum over the columns. The order of vanishing of the resulting polynomial at zero is the Fermat distance of the triple.  We also obtain a lower bound in terms of the first three Laplacian spectral moments. For graphs of diameter at most two, we derive an upper bound from the first two moments and express both gaps in terms of common neighbors. We characterize equality in each bound.
\end{abstract}

\maketitle

\section{Introduction}
Let \(G=(V,E)\) be a finite, connected, simple undirected graph with \(V=\{0,\ldots,n-1\}\), \(n\geq 3\), and \(m\) edges. Write \(d(u,v)\) for the distance between vertices \(u\) and \(v\). For three distinct vertices \(x,y,z\), put
\[
f_{xyz}(v)=d(x,v)+d(y,v)+d(z,v).
\]
The \textit{Fermat distance} of \(x,y,z\) is \(F(x,y,z)=\min_{v\in V} f_{xyz}(v)\). A vertex attaining the minimum is called a \textit{Fermat point} of the triple.

Let \(\mathcal S\) be the family of all three-element subsets of \(V\), and put \(N=|\mathcal S|=\binom n3\). For \(S=\{x,y,z\}\in\mathcal S\), we also write \(F(S)=F(x,y,z)\). The Wiener index, the Fermat-Wiener index and the mean Fermat distance of \(G\) are given by
\[
W(G)=\sum_{\{x,y\}\subseteq V}d(x,y),\
FW(G)=\sum_{S\in\mathcal S}F(S),\
\bar F(G)=\frac{FW(G)}{N},
\]
respectively.

The Steiner distance of a vertex set is the minimum number of edges in a connected subgraph containing the set \cite{chartrand1989steiner}. For a triple \(S\), this distance equals \(F(S)\). Indeed, shortest paths from a Fermat point to the three terminals connect them using at most \(F(S)\) edges. Conversely, in a minimum tree connecting \(S\), the three paths joining pairs of terminals have a unique common vertex \(v\). The paths from \(v\) to the terminals partition the edges of the tree, so the tree has at least \(f_{xyz}(v)\geq F(S)\) edges. The Steiner \(k\)-Wiener index \(SW_k(G)\) sums the Steiner distances over all \(k\)-element subsets of \(V\)~\cite{li2016steiner}. Hence \(FW(G)=SW_3(G)\).

For a tree \(T\) of order \(n\), the identity \(FW(T)=(n-2)W(T)/2\) \cite{kovse2021wiener} and the Laplacian eigenvalue formula for \(W(T)\) \cite{gutman1996quasi} give a spectral formula for \(FW(T)\). In a general graph, the three pairwise distances within a triple need not determine its Fermat distance. For example, consider the three leaves of \(K_{1,3}\) and three alternate vertices of \(C_6\). In both triples all pairwise distances are two. Their Fermat distances are three and four, respectively, since only the first triple has a common neighbor.

How can we recover \(F(S)\) from the Laplacian \(L\) of an arbitrary connected graph? Steiner distance matrices \cite{azimi2022steiner} and hypermatrices \cite{cooper2024generalization} record Steiner distances as entries. Here we start with the polynomial matrix \(C(t)=\operatorname{adj}(I+tL)\). The lowest power of \(t\) in its \((u,v)\)-entry has exponent \(d(u,v)\) and a positive coefficient \cite{chebotarev2002forest,herman2014zeros}. In column \(v\), the product of the entries in rows \(x,y,z\) therefore has lowest exponent \(f_{xyz}(v)\). Summing these products over \(v\) gives a three-leaf scaffold in the terminology of Martin \cite{martin2021scaffolds}. Positivity prevents cancellation at the lowest power, so its exponent is the required minimum.

Sections~\ref{sec:prelim} and~\ref{sec:main} develop this construction and give a recurrence for computing \(FW(G)\). In Section~\ref{sec:bounds} we ask what bounds can be obtained from the first few Laplacian spectral moments. We first relate \(FW(G)\) to the number of isolated vertices in the subgraphs induced by triples. We then use common neighbors to derive a lower bound for all connected graphs and an upper bound for graphs of diameter at most two, and characterize equality in each bound.

\section{Preliminaries}\label{sec:prelim}
Let \(d_v\) be the degree of vertex \(v\). The degree matrix \(D\) of graph \(G\) is then given by \(D=\operatorname{diag}(d_v: v\in V)\). Let \(A=(A_{uv})_{n\times n}\) be the adjacency matrix of \(G\), where \(A_{uv}=1\) if \(u\) and \(v\) are adjacent and 
\(A_{uv}=0\) otherwise. Let \(L=D-A\) be the Laplacian of \(G\). With \(I\) the identity matrix, set 
\[
C(t)=\operatorname{adj}(I+tL),
\]
where \(\operatorname{adj}M\) denotes the adjugate matrix of \(M\). Let \(C_{uv}(t)\) be the entry in row \(u\) and column \(v\) of \(C(t)\).

Let \(\sigma(u,v)\) count the shortest paths from \(u\) to \(v\), with \(\sigma(u,u)=1\). The next lemma relates \(C_{uv}(t)\) to shortest paths. It follows from the forest expansion of Chebotarev and Agaev \cite[Theorem~3$'$]{chebotarev2002forest}. We include a direct proof. 
\begin{lemma}\label{lem:pair}
For \(r=d(u,v)\), 
\[
C_{uv}(t)=\sigma(u,v)t^r+O(t^{r+1}),
\]
where \(O(t^j)\) denotes terms of degree at least \(j\).
\end{lemma}
\begin{proof}
Expand the inverse \((I+tL)^{-1} \) as a formal power series,
\[
C(t)=\det(I+tL)(I+tL)^{-1}=\det(I+tL)\sum_{j\ge0}(-L)^jt^j.
\]
A factor of \(-L=A-D\) represents either a step along an edge with weight \(1\) or a stay at a vertex \(w\) with weight \(-\deg w\). Thus \(((-L)^j)_{uv}=0\) for \(j<r\). In exactly \(r\) steps, only shortest paths can reach \(v\) from \(u\), and each has weight \(1\). Thus \(((-L)^r)_{uv}=\sigma(u,v)\). Multiplication by \(\det(I+tL)\), whose constant term is \(1\), preserves this first nonzero term. We thus have 
\[
C_{uv}(t)=\sigma(u,v)t^r+O(t^{r+1}),
\]
as desired.
\end{proof}
Lemma \ref{lem:pair} allows us to replace the monomial \(t^{d(u,v)}\) by \(C_{uv}(t)\). To represent \(F(x,y,z)\), take the entries for all three terminals in the same column \(v\). Summing their products over the possible \(v\), we have
\begin{equation}\label{eq:P}
	P_{xyz}(t):=\sum_{v\in V}C_{xv}(t)C_{yv}(t)C_{zv}(t).
\end{equation}
With \(x\) fixed, the factor \(C_{xv}(t)\) is independent of \(y\) and \(z\). This suggests using row \(x\) of \(C(t)\) as a set of column weights. Accordingly, define
\[
D_x(t)=\operatorname{diag}\big(C_{x,0}(t),\ldots,C_{x,n-1}(t)\big),\ M_x(t)=C(t)D_x(t)C(t)^{\mathsf T}.
\]
Right multiplication by \(D_x(t)\) multiplies column \(v\) of \(C(t)\) by \(C_{xv}(t)\). Subsequent multiplication by \(C(t)^{\mathsf T}\) then sums these products over the common index \(v\).

For a real polynomial \(p(t)=a_rt^r+a_{r+1}t^{r+1}+\cdots\) with \(a_r\ne0\), its order of vanishing at zero is \(\operatorname{ord}_t p=r\). For nonzero polynomials \(p,q\),
\begin{equation}\label{eq:product}
	\operatorname{ord}_t(pq)=\operatorname{ord}_t p+\operatorname{ord}_t q.
\end{equation}
If each of \(p_1,\ldots,p_m\) has a positive coefficient at its lowest power of \(t\), then
\begin{equation}\label{eq:min}
	\operatorname{ord}_t\!\left(\sum_{i=1}^m p_i\right)
	=\min_{1\le i\le m}\operatorname{ord}_t p_i .
\end{equation}
\section{Main results}\label{sec:main}
\begin{theorem}\label{thm:main}
	For any three distinct vertices \(x,y,z\), the matrix \(M_x(t)\) satisfies
	\[
	F(x,y,z)=\operatorname{ord}_t\!\big((M_x(t))_{yz}\big).
	\]
	Consequently, the Fermat-Wiener index of \(G\) is
	\begin{equation}\label{eq:main}
	FW(G)=\operatorname{ord}_t\!\big(\prod_{0\le x<y<z<n}(M_x(t))_{yz}\big)=\sum_{0\le x<y<z<n}\operatorname{ord}_t\big((M_x(t))_{yz}\big).
	\end{equation}
\end{theorem}
\begin{proof}
	By matrix multiplication, we directly obtain \((M_x(t))_{yz}=P_{xyz}(t)\). For each \(v\), Lemma \ref{lem:pair} and \eqref{eq:product} show that
	\[
	\operatorname{ord}_t\big(C_{xv}(t)C_{yv}(t)C_{zv}(t)\big)
	=d(x,v)+d(y,v)+d(z,v)=f_{xyz}(v).
	\]
	The coefficient of \(t^{f_{xyz}(v)}\) in this product is \(\sigma(x,v)\sigma(y,v)\sigma(z,v)>0\), which implies that even if several vertices minimize \(f_{xyz}\), their lowest terms cannot cancel. Applying \eqref{eq:min} to \eqref{eq:P}, we thus have
	\[
	\operatorname{ord}_t P_{xyz}(t)=\min_{v\in V}f_{xyz}(v)=F(x,y,z).
	\]
	Taking the order separately for each triple and then summing them, we prove \eqref{eq:main}.
\end{proof}
\begin{corollary}
We have \(\bar{F}(G)=\binom{n}{3}^{-1}\sum_{0\le x<y<z<n}\operatorname{ord}_t\big((M_x(t))_{yz}\big)\).
\end{corollary}
To evaluate \eqref{eq:main}, write
\[
C(t)=\sum_{j=0}^{n-1}B_jt^j,\ \det(I+tL)=\sum_{j=0}^{n}c_jt^j .
\]
Using Jacobi's determinant formula and the adjugate identity, we obtain
\[
\frac{d}{dt}\det(I+tL)=\operatorname{tr}(LC(t)),\ (I+tL)C(t)=\det(I+tL)I,
\]
where \(\operatorname{tr}(A)\) denotes the trace of \(A\). Comparing coefficients of \(t^{j-1}\) in the first identity and of \(t^j\) in the second, the coefficients $c_j$ and $B_j$ satisfy
\begin{equation}\label{eq:compute}
c_j=\frac{\operatorname{tr}(LB_{j-1})}{j},\ B_0=I,\ B_j=c_jI-LB_{j-1}\ (1\leq j\leq n-1).
\end{equation}

For each \(x=0,\ldots,n-3\), form \(M_x(t)\) and read the lowest exponent in each entry \((y,z)\) with \(x<y<z\). Adding these exponents, we obtain \(FW(G)\). Notice that terms of degree \(n\) or higher may be discarded, since a spanning tree connects every triple using at most \(n-1\) edges.

\begin{example}
Label the cycle \(C_5\) in cyclic order \(0,1,2,3,4\). Here \(L=2I-A\). From \eqref{eq:compute} we have \(c_1=10, c_2=35\), and 
\[
B_0=I,\ B_1=8I+A,\ B_2=19I+6A+A^2.
\]
Consequently, the first row of \(C(t)\) has the form \((a,b,c,c,b)\), where
\[
a=1+8t+21t^2+O(t^3),\ b=t+6t^2+O(t^3),\ c=t^2+O(t^3).
\]
The remaining rows are cyclic shifts of the first. The lowest term of each entry is already known, so the recurrence stops at \(B_2\). The ten triples form two classes of five under rotation. The table gives the five summands in \eqref{eq:P} for each representative.
\begin{center}
\renewcommand{\arraystretch}{1.15}
\begin{tabular}{@{}c ccccc c@{}}
	\hline
	\((x,y,z)\) & \(v=0\) & \(v=1\) & \(v=2\) & \(v=3\) & \(v=4\) & First term of \(P_{xyz}(t)\) \\
	\hline
	\((0,1,2)\) & \(abc\) & \(ab^2\) & \(abc\) & \(bc^2\) & \(bc^2\) & \(t^2\)\\
	\((0,1,3)\) & \(abc\) & \(abc\) & \(b^2c\) & \(ac^2\) & \(b^2c\) & \(2t^3\)\\
	\hline
	\end{tabular}
\end{center}
For \((0,1,2)\) only \(v=1\) attains order \(2\). For \((0,1,3)\) both \(v=0\) and \(v=1\) contribute \(t^3\). Using \eqref{eq:main}, we have 
\[
FW(C_5)=5\times2+5\times 3=25,\ \bar{F}(C_5)=\frac{5}{2}.
\]
\end{example}
\section{Bounds on \texorpdfstring{\(FW(G)\)}{FW(G)}}\label{sec:bounds}
Let \(\lambda_1,\ldots,\lambda_n\) be the eigenvalues of \(L\), counted with multiplicity \cite{chung1997spectral}. We use the unnormalized Laplacian spectral moments
\[
s_j=\operatorname{tr}(L^j)=\sum_{i=1}^n\lambda_i^j,\ j=1,2,3.
\]
Let \(T\) be the number of triangles in \(G\). Expanding the traces of \(L,L^2,L^3\) gives the standard moment identities \cite{preciado2010distributed}, 
\begin{equation}\label{eq:mom}
	s_1=2m,\ s_2=\sum_v d_v^2+2m,\ 
	s_3=\sum_v d_v^3+3\sum_v d_v^2-6T.
\end{equation}
We will use these identities to eliminate local counts from bounds on \(FW(G)\).

Dankelmann, Swart and Oellermann \cite[Theorem 5]{dankelmann1997average} count isolated vertices in induced subgraphs. Before applying convexity, they obtain, for \(2\le k\le n\),
\begin{equation}\label{eq:SW}
SW_k(G)\ge (k-1)\binom nk+\frac1k\sum_{v\in V}\binom{n-1-d_v}{k-1}.
\end{equation}
For \(S\in\mathcal S\), let \(e(S)\) and \(\operatorname{iso}(S)\) be the numbers of edges and isolated vertices in the induced subgraph \(G[S]\), respectively. \eqref{eq:mom} implies that
\begin{equation}\label{eq:B}
B:=\sum_{S\in \mathcal S} \operatorname{iso}(S)=\sum_{v\in V}\binom{n-1-d_v}{2}=3N-(n-1)s_1+\frac{s_2}{2}.
\end{equation}
Setting \(k=3\) in \eqref{eq:SW} yields
\[
FW(G)\geq2\binom{n}{3}+\frac{B}{3}.
\]
The following conclusion subsumes the preceding formula, and we adopt a new proof strategy.
\begin{theorem}\label{thm:two}
If \(r\) is the number of distinct positive Laplacian eigenvalues and \(h\) is the diameter of graph \(G\), then
\begin{equation}\label{eq:two}
	2\binom{n}{3}+\frac{B}{3} \leq FW(G) \leq2\binom{n}{3}+(h-1)B\leq 2\binom{n}{3}+(r-1)B.
\end{equation}
Equality on the left holds precisely for complete multipartite graphs. Equality in the upper bound involving \(h\) holds precisely when \(h\leq2\) and there is no independent triple.
\end{theorem}
\begin{proof}
We compare each \(F(S)\) to \(2+\operatorname{iso}(S)/3\) and \(2+(h-1)\operatorname{iso}(S)\). The following table gives sufficient estimates.
\begin{center}
\renewcommand{\arraystretch}{1.14}
\begin{tabular}{@{}cccl@{}}
\hline
\(e(S)\)&\(\operatorname{iso}(S)\)&Range of \(F(S)\)&Choice of center for the upper estimate\\
\hline
\(2,3\)&0&\(2\)&A terminal adjacent to both others\\
\(1\)&1&\([3,1+h]\)&An endpoint of the sole edge\\
\(0\)&3&\([3,2h]\)&Any terminal\\
\hline
\end{tabular}
\end{center}
A disconnected triple needs at least three edges. Summing the comparisons, we prove the first two inequalities in \eqref{eq:two}. Notice that \(I,L,\ldots,L^h\) are linearly independent by inspecting entries at distances \(h,h-1,\ldots,0\), and the minimal polynomial of \(L\) has degree \(r+1\). We thus have \(h\leq r\), whence the last inequality in \eqref{eq:two} holds.
	
Equality on the left of \eqref{eq:two} rules out triples inducing exactly one edge, since the lower estimate is strict for such triples. Hence the relation \(x\sim y\) defined by \(x=y\) or \(xy\notin E\) is transitive. Its equivalence classes form a complete multipartition of \(G\). Conversely, in a complete multipartite graph, each independent triple lies in one part and has a common neighbor in another part. All other triples are connected, so equality holds for every triple.
	
An independent triple makes the upper bound strict since \(2h<2+3(h-1)\) for \(h\geq2\). If \(h\ge3\), let \(a,b,c,d\) be the first four vertices of a diametral path. We therefore have \(F(a,c,d)=3<1+h\). Conversely, when \(h\le2\) and no triple is independent, equality follows from the first two rows in the above table. If \(e(S)\geq 2\), then \(F(S)=2\) and \(\operatorname{iso}(S)=0\). If \(e(S)=1\), then \(h=2\), \(F(S)=3\) and \(\operatorname{iso}(S)=1\). In either case, \(F(S)=2+(h-1)\operatorname{iso}(S)\). Summing over all triples yields the desired equality for the upper bound.
\end{proof}

Let \(U\) be the number of independent triples with a common neighbor, counting each triple only once. Let \(H\) count all triples in vertex neighborhoods, once for each common neighbor, including triples that contain an edge. Thus
\[
U\leq H=\sum_{v\in V}\binom{d_v}{3}.
\]
\begin{theorem}\label{thm:lower}
Every connected graph satisfies
\begin{equation}\label{eq:lower}
	FW(G)\ge L_3:=4N+s_2-\frac{s_3+(3n+2)s_1}{6}.
\end{equation}
For \(n\ge4\), equality holds if and only if both conditions below hold.
\begin{enumerate}
	\item The graph contains neither a triangle nor \(K_{2,3}\) as a subgraph.
	\item For every \(z\), any two distinct vertices at distance at least three from \(z\) are at distance exactly two from each other.
\end{enumerate}
If \(h\le2\), the second condition is automatic and \(FW(G)-L_3=H-U\).
\end{theorem}
\begin{proof}
Write \(\bm{1}_{\{P\}}\) for the indicator of a condition \(P\), and let \(u(S)=1\) if \(S\) contributes to \(U\) and \(0\) otherwise. Following the local distinction used for Steiner diameter in \cite{mao2015steiner}, put
\[
\ell(S)=4-e(S)+\bm{1}_{\{e(S)=3\}}-u(S).
\]
We have \(F(S)\ge\ell(S)\). 

A connected triple has Fermat distance two, whereas a one-edge triple has Fermat distance at least three. An independent triple has Fermat distance three precisely when a vertex is adjacent to all three terminals. Otherwise a center inside or outside the triple has Fermat distance at least four. As each edge belongs to \(n-2\) triples, we have \(\sum_{S\in\mathcal S}e(S)=(n-2)m\), and hence
\begin{equation}\label{eq:gap}
	\begin{aligned}
		\sum_S\ell(S)&=4N-(n-2)m+T-U,\\
		FW(G)-L_3&=H-U+\sum_S\big(F(S)-\ell(S)\big).
	\end{aligned}
\end{equation}
Indeed, by \eqref{eq:mom}, \(6H=s_3-6s_2+8s_1+6T\), so \(L_3=4N-(n-2)m+T-H\).

For \(n\geq4\), any triangle contains a vertex with a neighbor outside the triangle, by connectivity. Its neighborhood contains a nonindependent triple. In a triangle-free graph, every neighborhood is independent, so \(H>U\) precisely when two vertices have at least three common neighbors. This shows that \(H=U\) is equivalent to Condition 1. The excluded \(K_{2,3}\) need not be induced. The restriction \(n\geq4\) is relevant here because \(K_3\) satisfies equality in \eqref{eq:lower}.

Let \(p(S)=d(x,y)+d(y,z)+d(z,x)\) denote the perimeter of the triple \(S=\{x,y,z\}\). Suppose \(d(z,x),d(z,y)\ge3\). If \(xy\) is an edge, a tree connecting the triple with three edges would have to be a path of length three from \(z\) to \(x\) passing through \(y\), which is impossible. If \(d(x,y)\ge3\), summing the triangle inequalities via a center yields \(2F(S)\ge p(S)\ge9\). Either case yields \(F(S)>\ell(S)\). Therefore Condition 2 is necessary.

Conversely, under Condition 2, the isolated terminal of a one-edge triple lies within distance two of one of the endpoints. For an independent triple without a common neighbor, some pair \(x,y\) has distance two. If \(z\) is within distance two of either endpoint, choosing that endpoint as the center gives \(F(S)=4\). Otherwise choose \(w\) adjacent to both \(x\) and \(y\). Since \(xw\) is an edge and \(d(z,x)\ge3\), Condition 2 forces \(d(z,w)\leq2\). This proves \(F(S)=\ell(S)\) in all cases. When \(h\leq2\), Condition 2 always holds, which gives the claimed error term in \eqref{eq:gap}.
\end{proof}

The argument above shows that the case \(h\le 2\) is particularly important. For \(h\leq 2\), the local comparison in \eqref{eq:gap} is now exact, giving
\begin{equation}\label{eq:diam}
	FW(G)=4N-(n-2)m+T-U
	=4N-\frac{n-2}{2}\operatorname{tr}(A^2)+\frac16\operatorname{tr}(A^3)-U.
\end{equation}
Note that triple intersections can be read from matrices. For fixed \(x\), the \(yz\)-entry of \(A\operatorname{diag}(A_{xv}:v\in V)A\) counts the common neighbors of \(x,y,z\). Counting positive contributions for independent triples with \(x<y<z\) yields \(U\). The theorem below circumvents this computation.

A graph \(G\) is said to be \textit{claw-free} if it contains no induced subgraph isomorphic to \(K_{1,3}\). Equivalently, \(G\) is claw-free if and only if the neighborhood of every vertex contains no three pairwise nonadjacent vertices.
\begin{theorem}\label{thm:upper}
For \(h\leq2\),
\begin{equation}\label{eq:upper}
FW(G)\le U_2:=4N+\frac{s_2-(3n-5)s_1-n(n-1)}6.
\end{equation}
Equality holds precisely when \(G\) is claw-free and every nonadjacent pair has a unique common neighbor.
\end{theorem}
\begin{proof}
For each vertex \(x\in V(G)\), let \(\mathcal{N}(x)=\{v\in V(G):xv\in E(G)\}\) denote the open neighborhood of \(x\).	For distinct \(x,y\) put \(a_{xy}=|\mathcal N(x)\cap\mathcal N(y)|\).  Sums over nonedges below are unordered. Counting two-edge paths by their endpoints, we obtain
\[
\sum_v\binom{d_v}{2}=3T+\sum_{xy\notin E}a_{xy}.
\]
Here \(a_{xy}\geq1\) for each nonedge. Substituting \(\sum_v\binom{d_v}{2}=s_2/2-s_1\) into \eqref{eq:diam} gives the exact gap
\begin{equation}\label{eq:upgap}
U_2-FW(G)=U+\frac13\sum_{xy\notin E}(a_{xy}-1).
\end{equation}
An independent triple and one of its common neighbors induce a claw \(K_{1,3}\). Thus both terms vanish exactly under the stated conditions.
\end{proof}

\section{Conclusion}
The formula in Theorem \ref{thm:main} recovers each Fermat distance from the Laplacian by considering all possible centers of a triple. We also derive some upper and lower bounds for \(FW(G)\) using Laplacian spectral moments.

When the diameter is at most two, a connected triple has Fermat distance two and a triple inducing one edge has Fermat distance three. An independent triple contributes three to \(FW(G)\) if it has a common neighbor and four otherwise. This accounts for the term \(-U\) in \eqref{eq:diam}. In this case the lower bound \(L_3\) replaces \(U\) by \(H\). This introduces two sources of overcounting: a triple in a vertex neighborhood may contain an edge; an independent triple may lie in several neighborhoods. Their combined contribution yields the gap \(H-U\). For the upper bound, \eqref{eq:upgap} shows that each independent triple admitting a common neighbor contributes one to the gap. Each nonadjacent pair contributes an additional \(1/3\) for every common neighbor beyond the first. On \(C_5\), every vertex has degree two, so \(H=U=0\), and every nonadjacent pair has exactly one common neighbor. Thus \(L_3=FW(C_5)=U_2=25\), in agreement with the recurrence in Section \ref{sec:main}.

\section*{Acknowledgments}
The research is partially supported by the National Natural Science Foundation of China (No. 12301107) and the Natural Science Foundation of Shandong Province, China (No. ZR202209010046).

\end{document}